\documentclass[12pt,a4paper]{amsart}
\usepackage[T1]{fontenc}
\usepackage{lmodern}
\usepackage{amssymb,amscd,microtype}
\usepackage{xcolor}
\definecolor{darkgreen}{rgb}{0,0.45,0}
\usepackage[a4paper,margin=29.5mm,top=28mm,bottom=27mm,headheight=14pt,headsep=13pt]{geometry}
\usepackage[hidelinks,bookmarks=false,pdfauthor={Rene Marczinzik},
  pdftitle={A generalisation of the strong no loop theorem}]{hyperref}

\newtheorem{theorem}{Theorem}[section]
\newtheorem{lemma}[theorem]{Lemma}

\newtheorem{corollary}[theorem]{Corollary}
\theoremstyle{definition}

\DeclareMathOperator{\Hom}{Hom}

\DeclareMathOperator{\Ext}{Ext}
\DeclareMathOperator{\pd}{pd}
\DeclareMathOperator{\id}{id}

\DeclareMathOperator{\im}{Im}

\newcommand{\eps}{\varepsilon}
\newcommand{\modA}{\operatorname{mod}\!-\!A}
\newcommand{\iso}{\simeq}
\newcommand{\longto}[1]{\xrightarrow{\ #1\ }}
\newcommand{\selfext}{0\longrightarrow M\longto{i}E\longto{q}M\longrightarrow 0}

\title{A generalisation of the strong no loop theorem}
\author{Rene Marczinzik}
\address{Mathematical Institute of the University of Bonn, Endenicher Allee 60, 53115 Bonn, Germany}
\email{marczire@math.uni-bonn.de}
\date{}

\begin{document}
\begin{abstract}
Let $A$ be a quiver algebra with radical $J$ and let $E$ be the middle term of a
selfextension of an $A$-module $M$. We show that if $E$ has a uniserial
subquotient of dimension larger than $\dim_k M$, then $M$ has infinite
projective and injective dimension. As applications we obtain a common generalisation of the strong
no loop theorem for quiver algebras and a result of Erdmann,
Kl\'asz and Marczinzik for uniserial modules of the form $P/PJ^m$, where $P$ is an indecomposable projective module.
\end{abstract}
\maketitle

\section{Introduction}

Throughout this article $A=kQ/I$ denotes a finite dimensional
quiver algebra with Jacobson radical $J$ over an arbitrary field $k$. This means that $Q$ is a
finite quiver and $I$ is an admissible ideal of the path algebra $kQ$. We remark that when $k$ is an algebraically closed field, then every finite dimensional $k$-algebra will be Morita equivalent to a quiver algebra by a famous result of Gabriel \cite{Gab} (see also \cite[Corollary~I.6.10 and Theorem~II.3.7]{ASS}) and thus all our results in this article will hold for finite dimensional $k$-algebras with $k$ algebraically closed (with dimension replaced by composition length in Theorem~1.1).  We write $\pd_A M$ and $\id_A M$ for the projective and the
injective dimension of a module $M$, respectively.
The strong no loop theorem of Igusa, Liu and Paquette \cite{ILP} states
that a simple module $S$ over a quiver
algebra $A$ with $\Ext_A^1(S,S) \neq 0$ has infinite projective dimension. Note that the middle term of a nonsplit
selfextension of a simple module is uniserial, meaning it has a unique composition series. Recall that the classical no loop conjecture asserts that the quiver of an algebra of finite global dimension contains no loops (equivalently, $\Ext_A^1(S,S)=0$ for every simple $A$-module $S$), while its local strengthening, the strong no loop conjecture (due to Zacharia, see \cite{Ig,BFGZ} and Conjecture (7) on p. 410 of the book of Auslander, Reiten and Smal\o{} \cite{ARS}), asserts that $\Ext_A^1(S,S)=0$ whenever $\pd_A S<\infty$. The no loop conjecture was proved for Artin rings of global dimension two by Green, Gustafson and Zacharia \cite{GGZ}, and for finite dimensional quiver algebras (in particular, finite dimensional algebras over an algebraically closed field) Igusa \cite{Ig} showed how it follows from an earlier result of Lenzing \cite{Le} on nilpotent elements and trace functions in rings of finite global dimension. For the strong no loop conjecture, partial results were established for monomial algebras and left monomial rings \cite{Ig,BFGZ}, special biserial algebras \cite{LM}, and mild algebras \cite{Sk}, before Igusa, Liu and Paquette \cite{ILP} proved it for all finite dimensional quiver algebras. We call this result in \cite{ILP} for quiver algebras in the following the strong no loop theorem. We remark that an alternative proof was found by Han in \cite{Han}. More recently, the strong no loop theorem has been applied to the homological dimensions of idempotent subalgebras \cite{IP}, while stronger or broader versions continue to be studied---such as the still-open extension conjecture (see \cite{LM,ILP}), asking whether $\Ext_A^1(S,S)\neq 0$ implies $\Ext_A^i(S,S)\neq 0$ for infinitely many $i$, and the investigation of no-loop phenomena for indecomposable modules over Nakayama algebras and simple modules for group algebras by Erdmann, Kl\'asz and Marczinzik \cite{EKM} and Cruz and Marczinzik in \cite{CM}. We are motivated by the more general
question of what one can say about a module $M$ admitting a
selfextension whose middle term is uniserial, or at least has a uniserial subquotient of dimension larger than $\dim_k M$. The first case already generalises the strong no loop theorem, while the second also covers the case of Nakayama algebras.
Our main result is the following.

\begin{theorem}
Let $A=kQ/I$ be a finite dimensional quiver algebra. If the middle
term $E$ of a selfextension
\[
  \selfext
\]
has a uniserial subquotient of dimension greater than $\dim_k M$, then
\[
  \pd_A M=\id_A M=\infty.
\]
\end{theorem}
Here by a subquotient of $E$ we mean a module
of the form $N/L$ for submodules $L\subseteq N\subseteq E$.
In particular, this applies whenever $M\ne 0$ and $E$ is uniserial,
since then $U=E$ is a uniserial subquotient of $E$ and
$\dim_k E=2\dim_k M>\dim_k M$. 

Our main application gives a common generalisation of the strong no loop theorem and a result of Erdmann,
Kl\'asz and Marczinzik \cite{EKM} who proved the following result for the first time in the special case of Nakayama algebras, which are by definition those finite dimensional algebras where every indecomposable module is uniserial (over an algebraically closed field $k$, every finite dimensional Nakayama algebra is Morita equivalent to a Nakayama quiver algebra):
\begin{theorem}
Let $A=kQ/I$ be a quiver algebra with an indecomposable projective module $P$ and assume that $M=P/PJ^m$ is uniserial for some $m \geq 1$. If $\Ext_A^1(M,M) \neq 0$, then $\pd_A M= \id_A M= \infty$. In particular, this holds for every indecomposable module over a Nakayama quiver algebra.
\end{theorem}
Note that this theorem contains the strong no loop theorem as we have that every simple module $S \cong P/PJ$ is uniserial.

\section{A no loop theorem for certain uniserial modules}
We assume that the reader is familiar with the representation theory and homological algebra of finite dimensional algebras and refer for example to the textbooks \cite{ARS,ASS,SY}.
We keep the convention as in the introduction and denote
the Jacobson radical of $A$ by $J$ and multiply paths in quiver algebras from left to
right. We denote by $\modA$ the category of finitely generated  right $A$-modules and by $D=\Hom_k(-,k)$ the standard
duality. In particular, $A=kQ/I$ will be a quiver algebra unless otherwise stated.
Let $R=k[\eps]/(\eps^2)$ be the ring of dual numbers. Giving a left $R$-module structure on a $k$-vector space
$V$ is the same as giving a $k$-linear map $N\colon V\to V$ with $N^2=0$,
via $(\lambda+\mu\eps)v=\lambda v+\mu N(v)$ with $\lambda, \mu \in k$.
We will first prove three Lemmas in order to prove our main result.

\begin{lemma}\label{lem:free}
Let $\selfext$ be a selfextension of $M\in\modA$ and $d=\dim_kM$.
\begin{enumerate}
\item[(a)] Setting $\eps y=i(q(y))$ for $y\in E$ makes $E$ a left
  $R$-module, and $\eps(ya)=(\eps y)a$ for all $y\in E$, $a\in A$. In
  particular, for every $a\in A$ the right multiplication $E\to E$, given by 
  $y\mapsto ya$, is $R$-linear.
\item[(b)] If $m_1,\ldots,m_d$ is a $k$-basis of $M$ and $y_j\in E$ satisfy
  $q(y_j)=m_j$, then $y_1,\ldots,y_d$ is an $R$-basis of $E$ so that $E$ is a free $R$-module of rank $d$.
\end{enumerate}
\end{lemma}

\begin{proof}
(a) Since $qi=0$ we have $(iq)^2=i(qi)q=0$, so $N=iq$ defines an
$R$-module structure. Since $i$ and $q$ are $A$-linear,
$\eps(ya)=i(q(ya))=i(q(y))a=(\eps y)a$.

(b) First note that $\eps y_j=i(m_j)$ and $q(\eps y)=q(i(q(y)))=0$ for all $y \in E$.
Suppose $\sum_j(\lambda_j+\mu_j\eps)y_j=0$ with $\lambda_j,\mu_j\in k$.
Applying $q$ gives $\sum_j\lambda_jm_j=0$, so all $\lambda_j=0$. Then
$i(\sum_j\mu_jm_j)=\sum_j\mu_j\eps y_j=0$, and since $i$ is injective, all
$\mu_j=0$. Thus the $2d$ vectors $y_1,\ldots,y_d,\eps y_1,\ldots,\eps y_d$
are linearly independent over $k$. As $\dim_kE=2d$, they form a $k$-basis
of $E$, which gives that $y_1,\ldots,y_d$ is an $R$-basis.
\end{proof}
For the next Lemma, we remark that if we have an $A$-module $Y$, then we denote right multiplication by an element $x \in A$ by \[
  r_{Y,x}\colon Y\to Y,\qquad y\mapsto yx.
\]
We recall that the Cayley-Hamilton theorem for a general commutative ring $R$ states that for an $R$-linear endomorphism $f \colon X \rightarrow X$ of a finitely generated free $R$-module $X$, we have that $\chi_f(f)=0$ when $\chi_f$ denotes the characteristic polynomial of $f$, see for example \cite[Chapter~XIV, \S 3]{La}.

\begin{lemma}\label{lem:power}
Let $M$ be an $A$-module of dimension $d>0$ and let
\begin{equation}\label{eq:self}
  \selfext
\end{equation}
be a selfextension of $M$. If $\pd_A M<\infty$ or $\id_A M<\infty$,
then $Ex^d=0$ for every nilpotent element $x\in A$.
\end{lemma}

\begin{proof}
Fix a nilpotent element $x\in A$. Since $x^N=0$ for some $N$, right
multiplication by $x$ is a nilpotent endomorphism of every $A$-module.
Let $\sigma\colon 0\to X\longto{i'}Y\longto{q'}X\to 0$ be any selfextension of an  $A$-module $X$. By Lemma~\ref{lem:free}, applied
to $\sigma$, $Y$ is a free $R$-module of rank $\dim_kX$ with $\eps$ acting
as $i'q'$, and the right multiplication
\[
  r_{Y,x}\colon Y\to Y,\qquad y\mapsto yx,
\]
is $R$-linear. We put
\[
  \chi_\sigma(T)=\det\nolimits_R(T\,1_Y-r_{Y,x})\in R[T],
\]
the characteristic polynomial of $r_{Y,x}$ over $R$. We now show that if $X\neq 0$ and $\pd_AX<\infty$, then
$\chi_\sigma(T)=T^{\dim_kX}$ for every selfextension $\sigma$ of $X$.
We prove it by induction in several steps.

\smallskip
\noindent\emph{Step 1:}
Suppose $\sigma$ splits, and let $s\colon X\to Y$ be an $A$-linear map with
$q's=1_X$. Choose a $k$-basis $m_1,\ldots,m_e$ of $X$ and put $y_j=s(m_j)$.
Since $q'(y_j)=m_j$, the $y_j$ form an $R$-basis of $Y$ by
Lemma~\ref{lem:free}(b). If $m_jx=\sum\limits_{l}{c_{lj}m_l}$ with $c_{lj}\in k$, then
\[
  y_jx=s(m_jx)=\sum_l c_{lj}y_l.
\]
Hence the matrix of $r_{Y,x}$ in this $R$-basis is the matrix
$(c_{lj})$ of right multiplication by $x$ on $X$ over $k$, viewed as a
matrix over $R$. The latter is nilpotent over the field $k$, so its
characteristic polynomial is $T^e$. Note that computing the
determinant over $R$ or over $k$ gives the same result, as all entries lie
in $k$. Thus $\chi_\sigma(T)=T^{\dim_kX}$ for every split selfextension
$\sigma$ of any module $X$.

\smallskip
\noindent\emph{Step 2:}
If $X$ is projective, then every selfextension $\sigma$ of $X$ splits, so the claim holds for $\pd_AX=0$ by
Step~1.

\smallskip
\noindent\emph{Step 3:}
Let $n\geq 1$ and assume the claim for all nonzero modules of projective dimension
at most $n-1$. Let $M$ be a module with $\pd_AM = n$ and $\dim_k M=d$ and let
$\sigma_E\colon \selfext$ be a selfextension of $M$. Let $\pi \colon P \rightarrow M$ be a projective cover of $M$ with $K=\ker\pi$. Since $\pd_A M=n\geq 1$, $M$ is nonzero and non-projective, so $K\neq 0$, $\pd_AK=n-1$, and $\dim_kP=\dim_kK+d$. 

\emph{(3a)} Since $P$ is projective and $q$ is surjective,
there exists an $A$-linear map $f\colon P\to E$ with $qf=\pi$. Consider the
diagram with exact rows
\[
\begin{CD}
 0 @>>> P @>{u\mapsto(0,u)}>> P\oplus P @>{(u,v)\mapsto u}>> P @>>> 0\\
 @. @V{\pi}VV @V{\Phi}VV @V{\pi}VV @.\\
 0 @>>> M @>{i}>> E @>{q}>> M @>>> 0
\end{CD}
\qquad
 \Phi(u,v)=f(u)+i(\pi(v)).
\]
It commutes, since $\Phi(0,u)=i(\pi(u))$ and
$q(\Phi(u,v))=qf(u)+qi\pi(v)=\pi(u)$. The top row, which we call $\tau$,
is a split selfextension of $P$. The corresponding action of $\eps$ on
$P\oplus P$ is the composite of the two maps in the top row, that is,
$\eps(u,v)=(0,u)$.

\emph{(3b)} $\Phi$ is $A$-linear, and
it commutes with $\eps$, since
\[
  \Phi(\eps(u,v))=\Phi(0,u)=i(\pi(u))=i(q(\Phi(u,v)))=\eps\Phi(u,v).
\]
Thus $\Phi$ is $R$-linear.
$\Phi$ is also surjective: Let $y\in E$ and choose $u\in P$ with
$\pi(u)=q(y)$. Then $q(y-f(u))=0$, so $y-f(u)\in\ker q=i(M)$, and since
$\pi$ is surjective there exists $v\in P$ with $y-f(u)=i(\pi(v))$. Then
$\Phi(u,v)=y$.

\emph{(3c)} Let $W=\ker\Phi$, which is an $A$-submodule
and an $R$-submodule of $P\oplus P$. We obtain a selfextension
\begin{equation}\label{eq:kernel}
  \omega\colon\quad 0\longrightarrow K\longto{a}W\longto{b}K\longrightarrow 0,
  \qquad a(z)=(0,z),\quad b(u,v)=u.
\end{equation}
The maps are well defined: for $z\in K$ we have
$\Phi(0,z)=i(\pi(z))=0$, and $(u,v)\in W$ implies
$\pi(u)=q(\Phi(u,v))=0$. Clearly $a$ is injective and
$\ker b=\{(0,v)\in W\}=\{(0,v)\mid i(\pi(v))=0\}=\{(0,v)\mid v\in K\}=\im a$,
using that $i$ is injective. Finally $b$ is surjective: for $z\in K$ we
have $q(f(z))=\pi(z)=0$, so $f(z)\in i(M)$, and choosing $v\in P$ with
$i(\pi(v))=-f(z)$ gives $(z,v)\in W$ with $b(z,v)=z$.

The action of $\eps$ on $W$ coming from \eqref{eq:kernel} is
$ab(u,v)=(0,u)$. Thus it coincides with the restriction of the action of
$\eps$ on $P\oplus P$. Consequently
\[
  0\longrightarrow W\longrightarrow P\oplus P\longto{\Phi}E\longrightarrow 0
\]
is an exact sequence of $A$-modules and of $R$-modules, where $W$ carries
the $R$-structure of $\omega$, $P\oplus P$ that of $\tau$ and $E$ that of
$\sigma_E$. By Lemma~\ref{lem:free}, $W$ is free over $R$ of rank
$r=\dim_kK$.

\emph{(3d)} Let $w_1,\ldots,w_r$ be an
$R$-basis of $W$ and $e_1,\ldots,e_d$ an $R$-basis of $E$, and choose
$e_j'\in P\oplus P$ with $\Phi(e_j')=e_j$. Then
$w_1,\ldots,w_r,e_1',\ldots,e_d'$ is an $R$-basis of $P\oplus P$. Indeed,
for $z\in P\oplus P$ write $\Phi(z)=\sum_j\rho_je_j$ with $\rho_j\in R$.
Then $z-\sum_j\rho_je_j'\in W$, so these elements generate. If
$\sum_l\rho'_lw_l+\sum_j\rho_je_j'=0$, applying $\Phi$ gives
$\sum_j\rho_je_j=0$, so all $\rho_j=0$, and then all $\rho_l'=0$.

Let $C_W$ and $C_E$ be the matrices of $r_{W,x}$ and $r_{E,x}$ in the bases
$(w_l)$ and $(e_j)$. Since $W$ is an $A$-submodule, $w_lx\in W$ is an
$R$-linear combination of the $w_i$. Since $\Phi$ is $A$-linear,
$\Phi(e_j'x)=e_jx=\sum\limits_{l}(C_E)_{lj}e_l$, so
$e_j'x-\sum\limits_{l}(C_E)_{lj}e_l'\in W$. Hence in the basis
$w_1,\ldots,w_r,e_1',\ldots,e_d'$ right multiplication by $x$ on
$P\oplus P$ has the block form
\[
 \begin{pmatrix} C_W & *\\ 0 & C_E \end{pmatrix}.
\]
Taking determinants gives
$\chi_\tau=\chi_\omega\cdot\chi_{\sigma_E}$. By Step~1 applied to the
split selfextension $\tau$ and by the induction hypothesis applied to
$\omega$ (recall $\pd_AK =n-1$) we get
\[
  T^{\dim_k P}=\chi_\tau(T)
    =\chi_\omega(T)\,\chi_{\sigma_E}(T)
    =T^{\dim_k K}\chi_{\sigma_E}(T).
\]
Since $\dim_k P=\dim_k K+d$, this means
$T^{\dim_kK}\big(T^d-\chi_{\sigma_E}(T)\big)=0$. Multiplication by a
power of $T$ is injective on $R[T]$, so
$\chi_{\sigma_E}(T)=T^d$. This completes the induction and proves
the claim. We can now finish the proof.
Assume $\pd_AM<\infty$ and let $C$ be the matrix of $r_{E,x}$ in an
$R$-basis of $E$. By the claim, $\chi_C(T)=T^d$, so $C^d=0$ by
the Cayley-Hamilton theorem. Since $C^d$ is the matrix of
$(r_{E,x})^d=r_{E,x^d}$, we obtain $yx^d=0$ for all $y\in E$, that is,
$Ex^d=0$.
The case $\id_A M < \infty$ can be proved dually by looking at the opposite algebra $A^{op}$ with the $A^{op}$-module $DM$, which satisfies $\pd_{A^{op}} DM= \id_A M$. 
\end{proof}

We need one more Lemma before we can prove our main theorem. For a field extension $F/k$, we set $A_F=F\otimes_k A$, $X_F=F\otimes_k X$ for $X\in\modA$ (regarded as a right $A_F$-module), and $f_F=1_F\otimes f$ for an $A$-linear map $f$. 

\begin{lemma}\label{lem:generic}
Let $U\in\modA$ be uniserial of dimension $b\geq 1$ and let $F=k(t)$ be the
field of rational functions in one indeterminate $t$. Then there exists an
element $x\in J_F=F\otimes_kJ$ with
\[
  U_Fx^{b-1}\neq 0.
\]
\end{lemma}

\begin{proof}
If $b=1$ we can take $x=0$, as $x^0=1$ and $U_F\neq 0$. Let $b\geq 2$ and
put $U_j=UJ^j$. As $U$ is uniserial and all simple $A$-modules are one-dimensional, we have
\[
 U=U_0\supsetneq U_1\supsetneq\cdots\supsetneq U_{b-1}
       \supsetneq U_b=0,\qquad \dim_k(U_j/U_{j+1})=1\quad(0\leq j<b).
\]
For each $j<b$ choose $u_j\in U_j\setminus U_{j+1}$. Then we have
$U_j=ku_j\oplus U_{j+1}$ as vector spaces. Let $a_1,\ldots,a_s$ be a
$k$-basis of $J$.

\emph{Step 1:} Let $0\leq j\leq b-2$. For each $l$
we have $u_ja_l\in U_jJ=U_{j+1}=ku_{j+1}\oplus U_{j+2}$, so there are unique
scalars $c_{jl}\in k$ with
\[
  u_ja_l\equiv c_{jl}u_{j+1}\pmod{U_{j+2}}\qquad(1\leq l\leq s).
\]
We claim that for each $j$ at least one $c_{jl}$ is nonzero. Otherwise
$u_jJ\subseteq U_{j+2}$, and together with $U_{j+1}J=U_{j+2}$ and
$U_j=ku_j+U_{j+1}$ we would get
$U_{j+1}=U_jJ=u_jJ+U_{j+1}J\subseteq U_{j+2}$, contradicting
$U_{j+1}\supsetneq U_{j+2}$.

\emph{Step 2:} Put
\[
   x=\sum_{l=1}^s t^{l-1}\otimes a_l\in J_F.
\]
We have
$(U_{j+1})_F\subseteq(U_j)_F\subseteq U_F$ and we write $u$ for $1\otimes u$ in the following.
Then $(U_j)_F=Fu_j\oplus(U_{j+1})_F$, and $(U_{j})_Fx\subseteq(U_{j+1})_F$
because $U_jJ\subseteq U_{j+1}$. By Step~1, for $0\leq j\leq b-2$,
\[
  u_jx=\sum_{l=1}^s t^{l-1}\otimes u_ja_l\equiv\gamma_j\,u_{j+1}
  \pmod{(U_{j+2})_F},\qquad\gamma_j=\sum_{l=1}^sc_{jl}t^{l-1}\in k[t].
\]
Each $\gamma_j$ is a nonzero polynomial, because some $c_{jl}$ is nonzero and
the powers of $t$ are linearly independent over $k$. Hence $\gamma_j\neq 0$
in $F$.

\emph{Step 3:} We show by induction on $j$ that
\[
  u_0x^j\equiv\gamma_0\gamma_1\cdots\gamma_{j-1}\,u_j\pmod{(U_{j+1})_F}
  \qquad(0\leq j\leq b-1).
\]
For $j=0$ there is nothing to show. If it holds for some $j\leq b-2$, write
$u_0x^j=\gamma_0\cdots\gamma_{j-1}u_j+z$ with $z\in(U_{j+1})_F$. Then
$zx\in(U_{j+2})_F$ and $u_jx\equiv\gamma_ju_{j+1}$ modulo $(U_{j+2})_F$, which
gives the assertion for $j+1$. For $j=b-1$ we have $(U_b)_F=0$, so
\[
  u_0x^{b-1}=\gamma_0\gamma_1\cdots\gamma_{b-2}\,u_{b-1}.
\]
This is nonzero, since the $\gamma_j$ are nonzero elements of the field $F$
and $u_{b-1}\neq 0$ in $U_F$. Hence $U_Fx^{b-1}\neq 0$.
\end{proof}

We remark here that we worked over the field $k(t)$ in the previous proof in order to construct $x$ and show $\gamma_j \neq 0$, which might not be possible over finite fields. 

We can now prove our main result of this article:

\begin{theorem}\label{thm:main}
Let $A=kQ/I$ be a finite dimensional quiver algebra. If the middle
term $E$ of a selfextension
\[
  \selfext
\]
has a uniserial subquotient of dimension greater than $\dim_k M$, then
\[
  \pd_A M=\id_A M=\infty.
\]
\end{theorem}

\begin{proof}
We can assume that $M \neq 0$ and we set $d= \dim_k M$.
Let $U=N/L$ be a uniserial subquotient of $E$ with
$b=\dim_k U>d=\dim_k M$, where $L\subseteq N\subseteq E$ are submodules. Suppose, for a contradiction,
that $\pd_A M<\infty$ or $\id_A M<\infty$.

Let $F=k(t)$ and choose $x\in J_F$ with $U_Fx^{b-1}\neq 0$ as in
Lemma~\ref{lem:generic}.  Then $U_F\iso N_F/L_F$ is a subquotient of
$E_F$, and we have a selfextension of $A_F$-modules
\[
  0\longrightarrow M_F\longto{i_F}E_F\longto{q_F}M_F
      \longrightarrow 0.
\]
If $E_Fx^{b-1}=0$, then also $N_Fx^{b-1}=0$ and hence $U_Fx^{b-1}=0$.
We conclude that $E_Fx^{b-1}\ne 0$.

On the other hand, $A_F$ is a quiver algebra (indeed, $A_F\iso FQ/(F\otimes_k I)$, and $F\otimes_k I$ is admissible since $I$ is admissible), with Jacobson radical $J_F=F\otimes_k J$, $x$ is nilpotent (since it is contained in the Jacobson radical $J_F$, which is nilpotent because $J$ is nilpotent), and $\dim_F M_F=d>0$. Moreover, the exact additive functor $F\otimes_k -\colon \modA\to \operatorname{mod}\!-\!A_F$ preserves projectives (as $F\otimes_k A\iso A_F$) and finite dimensional injectives (as $F\otimes_k \Hom_k(A,k)\iso \Hom_F(A_F,F)$ as right $A_F$-modules since $\dim_k A<\infty$). Since $M\in\modA$ admits a minimal projective resolution and a minimal injective coresolution whose terms are all finite dimensional, applying $F\otimes_k -$ shows that $\pd_{A_F}M_F\leq \pd_A M$ and $\id_{A_F}M_F\leq \id_A M$, so $\pd_{A_F}M_F<\infty$ or $\id_{A_F}M_F<\infty$. Therefore Lemma~\ref{lem:power} applied over $A_F$  gives $E_Fx^d=0$. Since
$b-1\geq d$, this implies $E_Fx^{b-1}=E_Fx^d\,x^{b-1-d}=0$, a contradiction.
Therefore $\pd_AM=\id_AM=\infty$.
\end{proof}

We can now prove a common generalisation of the strong no loop theorem by \cite{ILP} and the Nakayama algebra results by \cite{EKM} for quiver algebras:
\begin{theorem} \label{secondmaintheorem}
Let $A=kQ/I$ be a quiver algebra with an indecomposable projective module $P$ and assume that $M=P/PJ^m$ is uniserial for some $m \geq 1$. If $\Ext_A^1(M,M) \neq 0$, then $\pd_A M= \id_A M= \infty$. In particular, this holds for every indecomposable module over a Nakayama quiver algebra.
\end{theorem}

\begin{proof}
Take a nonsplit exact sequence
\[
  \selfext
\]
and let $\pi\colon P\to M$ be the canonical epimorphism, so that
$\ker\pi=PJ^m$. By projectivity of $P$ there exists an $A$-linear map
$f\colon P\to E$ such that $qf=\pi$. Put $V=f(P)$, a submodule of $E$. We
show that $V$ is uniserial and $\dim_kV>\dim_kM$ and then we can apply
Theorem~\ref{thm:main} to the subquotient $V=V/0$ of $E$ to prove the assertion.
The restriction $q|_V\colon V\to M$ is
surjective, since $q(f(P))=\pi(P)=M$. Its kernel is
\[
 \ker(q|_V)=V\cap i(M)=f(\ker\pi)=f(PJ^m)=f(P)J^m=VJ^m.
\]
Note here that $f(p)$ belongs to $\ker q=i(M)$ if and only if $\pi(p)=0$, which
gives the second equality. If $VJ^m=0$, then $q|_V$ is an isomorphism and
$(q|_V)^{-1}$ followed by the inclusion $V\subseteq E$ is a section of $q$,
which is impossible since the sequence does not split. It follows that
$VJ^m\ne 0$ and
\[
   \dim_k V=\dim_k M+\dim_k VJ^m>\dim_k M.
\]

Now we show that $V$ is uniserial to finish the proof. The surjection $q|_V$ induces an isomorphism
$V/VJ^m\iso M$, and $VJ^m$ is a submodule of $i(M)\iso M$. Since $VJ^m\neq 0$ and $J$ is nilpotent, we have $VJ^j\supsetneq VJ^{j+1}$ for every $0\leq j<m$ (otherwise $VJ^j=(VJ^j)J$ would force $VJ^j=0$ and hence $VJ^m=0$). For each $0\leq j<m$, because $VJ^m\subseteq VJ^{j+1}\subseteq VJ^j$, we have
\[
  VJ^j/VJ^{j+1} \iso (VJ^j/VJ^m)/(VJ^{j+1}/VJ^m) = (V/VJ^m)J^j/(V/VJ^m)J^{j+1} \iso MJ^j/MJ^{j+1}.
\]
Since $M$ is uniserial and $VJ^j/VJ^{j+1}\neq 0$, each quotient $VJ^j/VJ^{j+1}$ ($0\leq j<m$) is simple. Moreover, $W=VJ^m$ is a nonzero submodule of the uniserial module $i(M)\iso M$, so $W$ is uniserial. Letting $r\geq 1$ be the Loewy length of $W$ (so $WJ^r=0$ and $WJ^t/WJ^{t+1}$ is simple for $0\leq t<r$), we have $WJ^t=(VJ^m)J^t=VJ^{m+t}$ for all $t\geq 0$ and thus $VJ^{m+r}=0$ and $VJ^j/VJ^{j+1}$ is simple for every $0\leq j<m+r$. Thus $V$ is uniserial.
Finally, if $A$ is a Nakayama quiver algebra, then it is well-known that every indecomposable $A$-module is isomorphic to the uniserial module$P/PJ^m$ for some $m \geq 1$ and an indecomposable projective module $P$, see for example \cite[Theorem I.10.5]{SY}.
\end{proof}

We can now directly obtain a proof of the strong no loop theorem from the previous theorem. Due to its importance, we also state it as a theorem.
We remark that in a quiver algebra $A=kQ/I$ for a simple $A$-module $S_v$ corresponding to the vertex $v$, we have that $\dim_k\Ext_A^1(S_v,S_v)$ is the
number of loops at $v$, see for example \cite[Lemma~III.2.12]{ASS} (we note that \cite{ASS} works over algebraically closed fields, but the same proofs also work in the general case for quiver algebras). 
\begin{theorem}
Let $A=kQ/I$ be a finite dimensional quiver algebra with a simple $A$-module $S$ such that $\Ext_A^1(S,S) \neq 0$. Then $\pd_A S=\id_A S=\infty$. In particular, if there is a loop in the quiver $Q$ then $A$ has infinite global dimension.
\end{theorem}
\begin{proof}
$S \cong P/PJ$ is uniserial and the result follows from theorem \ref{secondmaintheorem}.
\end{proof}

Due to its importance, we state the following corollary, which follows immediately from the fact that every finite dimensional $k$-algebra $A$ over an algebraically closed field $k$ is Morita equivalent to a quiver algebra as noted in the introduction already:
\begin{corollary}
Let $A$ be a finite dimensional $k$-algebra over an algebraically closed field $k$ with a simple $A$-module $S$ such that $\Ext_A^1(S,S) \neq 0$. Then $\id_A S=\pd_A S= \infty$.
\end{corollary}

\section{AI statement and history}
Around 2019, the author came up with the conjecture (see for example \cite{MO}) that if we have a short exact sequence
\[0 \rightarrow M \rightarrow E \rightarrow M \rightarrow 0\]
with all terms uniserial and $\Ext_A^1(M,M) \neq 0$,
then $M$ has infinite projective dimension which generalises the strong no loop theorem for quiver algebras from \cite{ILP}. Computational evidence was obtained with the help of the GAP package QPA \cite{QPA}. 
The proof of the stronger statement given in the main theorem was
developed with the assistance of GPT-6.3 Astra. Claude Fable 5.2
assisted with literature searches, presentation and proofreading.
The author takes full responsibility for the content of this article.

\end{document}